\documentclass[11pt]{article}
\usepackage[margin=1in]{geometry}
\usepackage{amsmath,amssymb,amsthm,booktabs,tikz}
\usepackage[colorlinks=true,linkcolor=blue!50!black,citecolor=blue!50!black,urlcolor=blue!50!black]{hyperref}
\newtheorem{theorem}{Theorem}[section]
\newtheorem{lemma}[theorem]{Lemma}

\newcommand{\ed}{\operatorname{edim}}
\newcommand{\one}{\mathbf{1}}
\newcommand{\Th}{\Theta}
\newcommand{\V}{\mathcal V}
\newcommand{\E}{\mathcal E}
\newcommand{\Z}{\mathbb Z}
\title{Settling the Cyclomatic Bound for Metric and Edge Metric Dimensions of Bicyclic Graphs}
\author{Mostafa Mohamed Samy Mostafa\\[3pt]
\small Cairo University, Cairo, Egypt\\
\small\texttt{mostafa\_m\_samy@stud.cu.edu.eg}\\
\small\href{https://orcid.org/0009-0004-4026-0349}{ORCID 0009-0004-4026-0349}}
\date{}
\begin{document}
\maketitle
\begin{abstract}
We give a computer-assisted proof that the metric dimension and edge metric dimension of a connected simple bicyclic graph differ by at most two. This settles the cyclomatic-number-two case of a conjecture of Sedlar and \v Skrekovski. The cactus case follows from their formulas. For the remaining graphs we reduce arbitrary attached trees to a set of forced landmark locations on a theta core and at most one residual path per root. We give an exact optimization formula for both dimensions on a general nonempty cyclic core. For theta cores, two prescribed distinct active roots can always be supplemented by at most two landmarks that resolve vertices and edges simultaneously. A table with at most three choices per row reduces this assertion to six unsatisfiable formulas in quantifier-free linear integer arithmetic. Four further formulas cover the construction with three new landmarks. The path lengths in these checks are unbounded. The bound is attained on a six-vertex cactus.
\end{abstract}

\section{The problem}
All graphs are finite, simple, connected and unweighted. For a vertex $w$ put
$d(uv,w)=\min\{d(u,w),d(v,w)\}$. For an ordered landmark set $W$, write
$r_W(X)=(d(X,w))_{w\in W}$ for a vertex or edge $X$. A vertex generator distinguishes all pairs of vertices by these vectors. An edge generator distinguishes all pairs of edges. Their minimum sizes are $\dim G$ and $\ed G$, respectively \cite{hm,kelenc}. We call a set simultaneous if it is a generator of both kinds. We never require a vertex to be distinguished from an edge of the same graph.

Sedlar and \v Skrekovski \cite[Conjecture~14]{bounds} asked whether
\[
 |\dim G-\ed G|\le |E(G)|-|V(G)|+1
\]
for $G\ne K_2$. The right side is the cyclomatic number $\nu(G)$. Their cactus formulas \cite{cactus} cover graphs whose cycles are edge-disjoint. Already at $\nu=2$ two cycles can share a path of arbitrary length. Our result handles this overlap together with arbitrary pendant trees.

\begin{theorem}\label{main}
If $\nu(G)=2$, then $|\dim G-\ed G|\le 2$. The constant is best possible.
\end{theorem}

The difficulty with tree attachments is visible even for paths. If two roots have distance vectors differing by a constant, unequal depths can erase that difference. Also, the first edge of a pendant path can have the vector of a core edge. We isolate these obstructions using a restriction of the doubly resolving condition of C\'aceres et al.\ \cite{double}. The reduction is related to point attachment \cite{primary}. It retains a separate condition for comparing core and pendant edges. Work on graphs of minimum degree at least two \cite{minimum} concerns the core geometry, whereas here the projections of landmarks in trees may be prescribed in advance.

\subsection{Core types and the cactus case}
Deleting a leaf preserves $\nu$. In the resulting 2-core $H$ of a bicyclic graph,
$\sum_{v\in V(H)}(\deg_H(v)-2)=2$. Thus there is either one vertex of degree four or two of degree three. Tracing maximal chains with internal degree two gives two cycles with a common vertex in the first case. In the second case there is either a cycle at each end of a connecting path, or three internally disjoint paths between two poles. The latter core is denoted by $\Th(a,b,c)$ with $1\le a\le b\le c$ and $b\ge2$. Trees attached at single roots do not change the cycles.

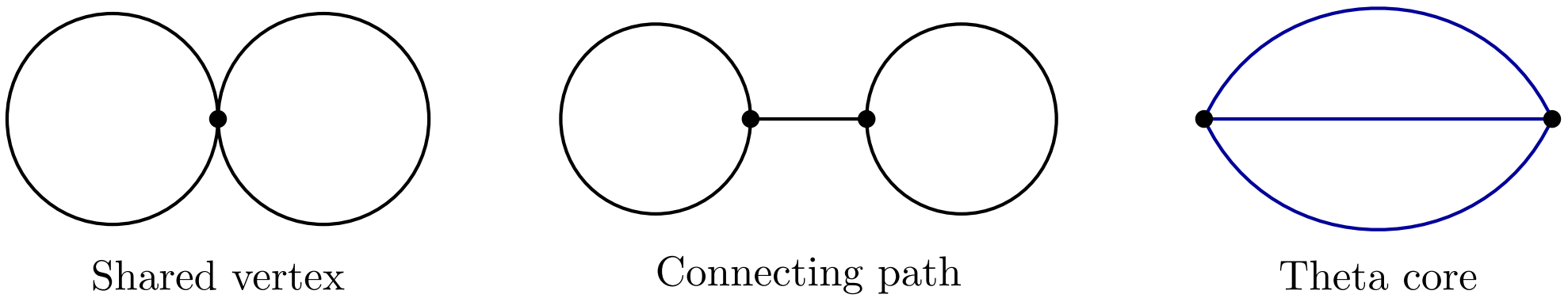
\begin{figure}[ht]
\centering
\begin{tikzpicture}[scale=.88,thick,every node/.style={font=\small}]
\draw (-1,0) circle (1) (1,0) circle (1);
\fill (0,0) circle (2.4pt);
\node at (0,-1.48){Shared vertex};
\begin{scope}[xshift=5.6cm]
\draw (-1.45,0) circle (.9) (1.45,0) circle (.9) (-.55,0)--(.55,0);
\foreach \x in {-.55,.55}\fill (\x,0) circle (2.4pt);
\node at (0,-1.48){Connecting path};
\end{scope}
\begin{scope}[xshift=11cm]
\draw[blue!60!black] (-1.65,0)--(1.65,0) (-1.65,0) .. controls (-1,1.4) and (1,1.4) .. (1.65,0)
(-1.65,0) .. controls (-1,-1.4) and (1,-1.4) .. (1.65,0);
\foreach \x in {-1.65,1.65}\fill (\x,0) circle (2.4pt);
\node at (0,-1.48){Theta core};
\end{scope}
\end{tikzpicture}
\caption{The three core topologies. Curves denote chains, with degree-two vertices suppressed. Only the rightmost topology requires the theta argument.}
\end{figure}

For a cactus with $t$ cycles, Theorem~14 and Corollary~15 of \cite{cactus} give a common lower bound $L_{\rm cat}+B_{\rm cat}$ and a common upper bound $L_{\rm cat}+B_{\rm cat}+t$ in the notation of that paper. The lower bound follows by dropping the nonnegative correction terms in both formulas. Here $t=2$, proving the required inequality in the first two cases.

\subsection{Sharpness}
Take triangles $oab$ and $ocd$ and add the leaf $s$ at $o$. The pair $a,c$ gives, in the order $o,a,b,c,d,s$, the distinct vectors
$(1,1),(0,2),(1,2),(2,0),(2,1),(2,2)$.
One landmark cannot separate the vertices of a cycle-containing graph, since a singleton vertex generator forces each distance layer to have size at most one and hence the graph to be a path.
Among the five edges incident with $o$, two with unselected outer endpoints have equal distance to every landmark. Thus at least four landmarks are required. Taking $a,b,c,d$ works since the zero coordinates distinguish all seven edges. Hence the dimensions are two and four.

\section{An exact reduction to the core}\label{red}
Let $G$ now have any nonempty 2-core $H$. Removing core edges leaves trees $T_v$ rooted at $v\in V(H)$, including singleton trees. Depth is measured from the root. At each node $u$ a leg is a child branch that is a path from $u$ to a leaf, without further branching. Write $m(u)$ for their number and set
\[
 L_v=\sum_{u\in T_v}\max\{0,m(u)-1\},\qquad
 L=\sum_v L_v,\qquad A=\{v:L_v>0\}.
\]
In each tree form $W_{\rm br}$ by selecting the terminal leaf on every leg except one at each node having legs. Leave a shortest leg unselected at the root. The selected legs have disjoint interiors and endpoints away from their attachment nodes, so the total cost is $L$. Write $\ell_v$ for the shortest root leg length, or zero if none exists.

\begin{lemma}\label{local}
Every generator of either kind contains at least $L_v$ vertices of $T_v-\{v\}$ for each $v$ and meets trees at at least two distinct roots. In the canonical selection, every child branch containing further branching contains a landmark.
\end{lemma}
\begin{proof}
Two empty legs at a node leave their first vertices and their first edges indistinguishable from outside. The resulting demands add because the sets of vertices on the legs, excluding their origins, are disjoint. With landmarks at a single root tree, two distinct core neighbors of that root tie, as do their incident edges to the root. Finally, a deepest branching node in a non-path child branch has at least two legs.
\end{proof}

For $Z\subseteq V(H)$ start with $W_{\rm br}$. At each $v\in Z$ select the terminal leaf of the remaining root leg if it exists. If $T_v$ is a singleton select $v$ itself. Where every child branch already contains a landmark and $v\in A$, no addition is needed. The projected landmarks are exactly $S=A\cup Z$. The cost is at most $L+|Z|$. Set
\[
 t_v=\begin{cases}0&v\in Z,\\ \ell_v&v\notin Z.\end{cases}
\]
Use core distances to define $R(v)=r_S(v)$ and $F(e)=r_S(e)$ for $e\in E(H)$. For a nonnegative integer vector $t$, form the following \emph{indexed} collections. Each index represents a different object.
\begin{align*}
 \V(S,t)&=\big( R(v)+h\one : v\in V(H),\ 0\le h\le t_v\big),\\
 \E(S,t)&=\big(F(e):e\in E(H)\big)\ \sqcup\
 \big(R(v)+h\one:v\in V(H),\ 0\le h<t_v\big).
\end{align*}
Heights are integers. Write $D_V$ and $D_E$ for the respective conditions that the entries are pairwise distinct.

\begin{lemma}[Lifting]\label{lift}
If $|S|\ge2$, the canonical selection augmented at $Z$ resolves vertices exactly when $D_V$ holds, and edges exactly when $D_E$ holds.
\end{lemma}
\begin{proof}
A landmark outside $T_v$ distinguishes depths within $T_v$, with the depth of an edge defined by its shallower endpoint. For two vertices of equal depth take their last common ancestor. At least one of the two diverging branches contains a landmark by the construction. Its path to one vertex shares at least one additional edge, which distinguishes the pair. For equal-depth edges use the last common ancestor of their deeper endpoints. If the two edges immediately leave this ancestor, a landmark in one branch is one unit closer to its edge. Otherwise the same shared-path argument applies to their shallower endpoints, with taking a minimum over endpoints only improving the separation on the landmark side.

Consider an object $X$ of depth $h$ in a root child branch containing a landmark $w$, including the entering edge. For a vertex in this branch, the paths from $v$ to $X$ and $w$ share their first edge. For an edge with $h\ge1$ use its shallower endpoint, and for $h=0$ use its deeper endpoint. In all cases
\[
 d(X,w)\le h+d(v,w)-1.
\]
For any object $Y$ of the same kind outside the tree (including core edges), $d(Y,w)=d(Y,v)+d(v,w)$. An external landmark $w'$ satisfies $d(X,w')=h+d(v,w')$ and $d(Y,w')\le d(Y,v)+d(v,w')$. Thus
\[
 d(X,w)-d(Y,w)\le h-d(Y,v)-1
 < h-d(Y,v)\le d(X,w')-d(Y,w').
\]
This excludes equality of representations. The unit saving is essential for an entering edge.

All remaining objects are core objects or lie on a root leg containing no landmark. For a landmark $w\in T_z$, their coordinate is exactly the corresponding entry of the displayed collection at $z$, plus $d(z,w)$. Repeated projections merely repeat coordinates with fixed offsets. Since each $z\in S$ occurs, equality is preserved in both directions. This proves the assertion.
\end{proof}

\begin{theorem}[Exact core optimization]\label{opt}
For $X=V,E$, write $d_V(G)=\dim G$ and $d_E(G)=\ed G$. Then
\[
 d_X(G)=L+\min\{|Z|: Z\subseteq V(H),\ |A\cup Z|\ge2,\ D_X(A\cup Z,t)\}.
\]
\end{theorem}
\begin{proof}
Lemma~\ref{lift} gives the upper bound. Conversely take any minimum generator $W$ of the specified kind, and put $S=\{v:W\cap T_v\ne\varnothing\}$, identifying trees with their vertex sets. Include in $Z$ every $v\in S\setminus A$ and each $v\in A$ with at least one root leg and all root legs occupied. In the latter case the root demand $m(v)-1$ is exceeded by at least one. In the former case the tree contributes at least one beyond its zero demand. Hence $L+|Z|\le |W|$ and $A\cup Z=S$ by Lemma~\ref{local}.

At any $v$ with $t_v>0$ there is an empty root leg of length at least $t_v$ under $W$. Use its initial segment of length $t_v$. The core and these segments have exactly the equality relations in the indexed collections, by the same projection argument. Therefore $D_X$ holds, proving the reverse inequality.
\end{proof}

The optimization retains only $H,A$ and the shortest root leg lengths in addition to $L$. Lengths can even be capped at $\operatorname{diam}(H)+1$. Indeed a tie between different root columns requires a height difference at most the diameter, and subtracting the smaller height preserves it. A tie with a core edge requires a height at most the diameter. This gives a finite reduction independent of the total order of the attached trees.

\section{Landmark choices on a theta core}
We seek choices that work for every length of every residual leg. Let $S$ be a nonempty set of core landmarks and $Z\subseteq S$ the roots at which residual legs are forbidden. Set $U=V(H)\setminus Z$. Call $(S,Z)$ admissible if the following conditions hold.
\begin{enumerate}
\item[(V)] For distinct $u,v\in U$, $R(v)-R(u)\notin\Z\one$.
\item[(E)] Distinct core edges have distinct vectors $F$.
\item[(M)] For $u\in U$ and any core edge $e$, $F(e)-R(u)\notin\Z_{\ge0}\one$.
\end{enumerate}
Here $\Z\one$ means all integer multiples of $\one$.
By subtraction these are exactly the conditions for both indexed collections to have distinct entries for all finite lengths outside $Z$. In checking (V), a root $z\in Z$ has only height zero and is separated from every other root column by its own coordinate. For (M) the first pendant edge has height zero, explaining the weak inequality. Adding coordinates to $S$ preserves admissibility, as does enlarging $Z$ within $S$.

\subsection{Coordinates and candidate sets}
Index the paths as $P_0,P_1,P_2$ of lengths $L_0=a,L_1=b,L_2=c$. Write $P_r[h]$ for the vertex $h$ steps from the left pole $O$. The right pole is $O'$. A bar reverses all paths, so $\overline{P_r[h]}=P_r[L_r-h]$. Define
\[
 t_b=\left\lfloor\frac{a+b-1}{2}\right\rfloor,\qquad
 t_c=\left\lfloor\frac{a+c-1}{2}\right\rfloor,
\]
\[
 B=P_1[t_b],\quad C=P_2[t_c],\quad
 D=P_1[t_b+1],\quad E=P_2[t_c+1],\quad I=P_0[1].
\]
The inequalities $1\le t_b\le b-1$, $1\le t_c\le c-1$ make every expression legal. $D,E,I$ may be poles. Repeated vertices are counted only once.

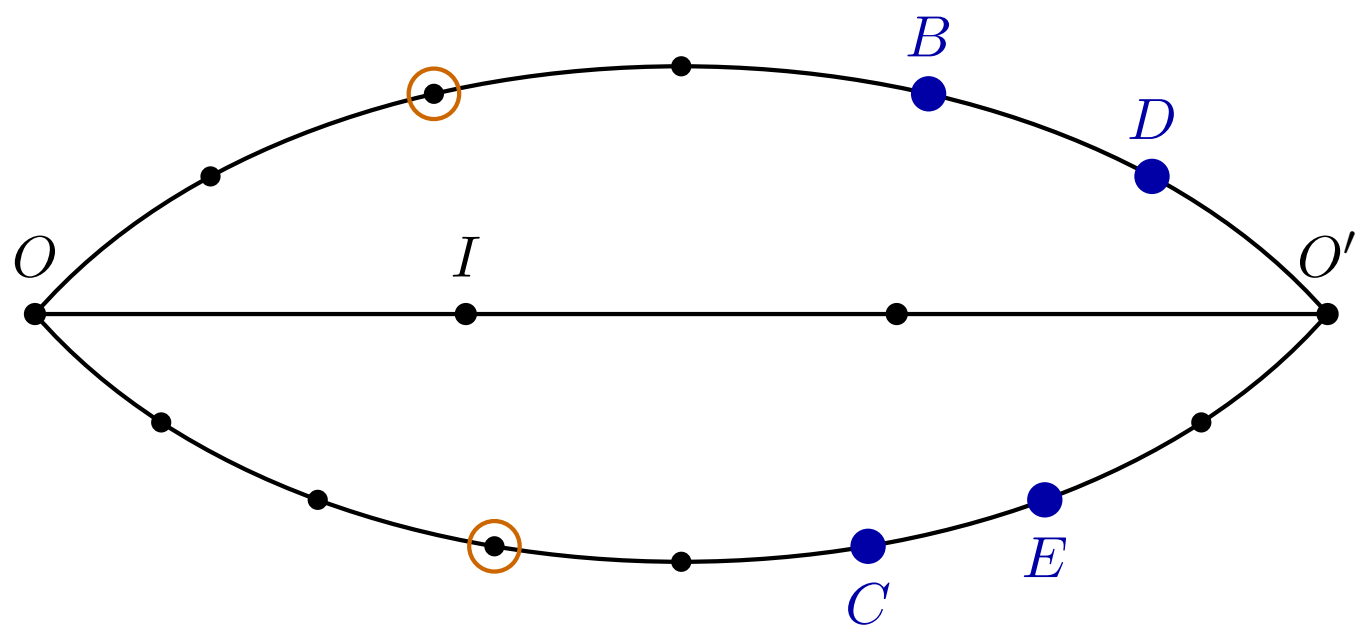
\begin{figure}[ht]
\centering
\begin{tikzpicture}[scale=.95,thick]
\coordinate (l) at (0,0);\coordinate (r) at (9,0);
\draw (l)--(r);
\draw (l) .. controls (2,2.3) and (7,2.3) .. (r);
\draw (l) .. controls (2,-2.3) and (7,-2.3) .. (r);
\foreach \x/\lab in {0/O,3/I,6/{},9/O'}{\fill (\x,0) circle (2.2pt) node[above=3pt]{$\lab$};}
\foreach \j in {1,...,5}{
\path (l) .. controls (2,2.3) and (7,2.3) .. (r) coordinate[pos=\j/6] (b\j);
\fill (b\j) circle (2pt);}
\foreach \j in {1,...,7}{
\path (l) .. controls (2,-2.3) and (7,-2.3) .. (r) coordinate[pos=\j/8] (c\j);
\fill (c\j) circle (2pt);}
\foreach \x/\lab in {b4/B,b5/D}{\fill[blue!65!black] (\x) circle (3.5pt) node[above=3pt]{$\lab$};}
\foreach \x/\lab in {c5/C,c6/E}{\fill[blue!65!black] (\x) circle (3.5pt) node[below=3pt]{$\lab$};}
\draw[orange!80!black] (b2) circle (5pt) (c3) circle (5pt);
\end{tikzpicture}
\caption{Coordinates on $\Th(3,6,8)$.\label{example} The circled roots $P_1[2],P_2[3]$ use row $12$ of Table~\ref{choices}. The candidates there are $\{D,\bar E\}$ and $\{B,E\}$, with $\bar E=P_2[2]$.}
\end{figure}

\begin{lemma}[Three landmarks]\label{three}
The pair $(Z,Z)$ is admissible for the following choices:
\[
 Z=\begin{cases}
 \{O,B,C\}&a\ge2,\\
 \{B,C,E\}&a=1,\ c\text{ odd},\\
 \{B,C,D\}&a=1,\ c\text{ even},\ b\text{ odd},\\
 \{O,B,C\}&a=1,\ b,c\text{ even}.
 \end{cases}
\]
\end{lemma}

\begin{lemma}[Two prescribed roots]\label{two}
Let $u,v$ be any distinct vertices of $H=\Th(a,b,c)$. There is a set $Z$ of at most two vertices such that $(\{u,v\}\cup Z,Z)$ is admissible. At least one option in the applicable row of Table~\ref{choices} works.
\end{lemma}

Represent poles exclusively on $P_0$ when indexing $u,v$. Order their path indices $p\le q$, writing $u=P_p[i]$, $v=P_q[j]$. For equal path indices order $i<j$. By reversing both poles if necessary assume $2i\le L_p$. When $p=q$ reorder again after reversal, since $L_p-j<L_p-i$. Use the resulting orientation throughout the table.

\begin{table}[ht]
\centering
\caption{Alternatives for $Z$. Each entry is a pair of roots to protect. A blank means no further option is required.}\label{choices}
\begin{tabular}{cccc}
\toprule
$pq$ & First & Second & Third\\\midrule
00 & $B,\bar C$ & & \\
01 & $D,\bar C$ & $\bar D,C$ & \\
02 & $\bar B,E$ & $B,\bar E$ & \\
11 & $I,C$ & $D,C$ & $O,C$ \\
12 & $D,\bar E$ & $B,E$ & \\
22 & $I,B$ & $B,E$ & $O,B$ \\
\bottomrule
\end{tabular}
\end{table}

\paragraph{Why the alternatives matter.}
In Figure~\ref{example} take the coordinate order $P_1[2],P_2[3],B,E$ for the second option. Both the right pole $O'$ and the core edge $P_0[2]O'$ have vector $(4,5,2,2)$. If an empty leg starts at $O'$, its first edge ties with this core edge. In contrast the first option $D,\bar E$ passes all three tests. Thus checking core edge resolution alone would omit a possible obstruction. To implement the table, test each option in order until one passes. With at most four projected coordinates, comparison of every pair of core objects takes $O(|V(H)|^2)$ time per option after computing the distance vectors.

\section{Computer-assisted proof of Lemmas~\ref{three} and~\ref{two}}\label{verify}
We give the complete arithmetic reduction. The decision step uses two SMT solvers. It involves no upper cutoff on lengths or attachment depths. Appendix~\ref{code} includes the primary executable check.

\subsection{Representing the objects}
Give each edge length two and represent the edge by its midpoint. A point $(r,x)$ has integer coordinate $x$ along $P_r$ and satisfies
\[
 0\le r\le2,\qquad 0\le x\le 2L_r,\qquad
 r=0\ \text{or}\ 0<x<2L_r .
\]
Even positions represent vertices and odd positions represent edges. Each object has a unique representation, including both poles. For a landmark $w=P_k[z]$, set
\begin{align*}
 U_w&=\min(2z,2L_k-2z+2a),&
 V_w&=\min(2L_k-2z,2z+2a),\\
 J_w(r,x)&=\min(x+U_w,2L_r-x+V_w).
\end{align*}
The distance to $w$ in the subdivided graph is
\[
 d_w(r,x)=\begin{cases}
 \min(J_w(r,x),|x-2z|)&r=k,\\
 J_w(r,x)&r\ne k.
 \end{cases}
\]
Indeed the poles are $2a$ apart. A shortest route either stays on a common path or reaches a pole before reaching $w$. All listed alternatives are lengths of walks, so repetitions cannot cause a spurious underestimate. At a vertex $d_w$ equals twice the usual distance. At an edge midpoint it equals twice the usual edge distance plus one.

\subsection{A counterexample formula}
For an option $Z$ and prescribed list $A_0$ (empty or the two roots), take $S=A_0\cup Z$. Repetitions in the list of coordinates are harmless. For distinct valid points $X=(r,x)$ and $Y=(s,y)$ put
\[
 \Delta_w=d_w(Y)-d_w(X),\qquad
 Q_Z(X)=\bigwedge_{z\in Z}(d_z(X)>0).
\]
For vertices $Q_Z$ means membership in $U$. Define $\operatorname{Bad}(A_0,Z;X,Y)$ by requiring all $\Delta_w$ for $w\in S$ to be equal to one common value $\delta$, and requiring one of the following:
\begin{center}
\begin{tabular}{cll}
\toprule
Failure & Parities of $x,y$ & Additional requirements\\\midrule
(V) & even, even & $Q_Z(X),Q_Z(Y)$\\
(E) & odd, odd & $\delta=0$\\
(M) & even, odd & $Q_Z(X),\ \delta\ge1$\\
\bottomrule
\end{tabular}
\end{center}
For (M) the common difference is $2h+1$ with $h\ge0$, since the second object is an edge. Thus the disjunction is equivalent in both directions to a violation of admissibility. The mixed case only needs one orientation.

For each of the four regions in Lemma~\ref{three}, the query requires a bad pair for its single option. For row $pq$ of Table~\ref{choices}, impose
\[
 \mathbf{1}_{p\ne0}\le i,\quad 2i\le L_p,\quad
 \mathbf{1}_{q\ne0}\le j\le L_q-\mathbf{1}_{q\ne0},\quad
 (p=q\Rightarrow i<j).
\]
In all ten queries the common domain is $a\ge1,\ b\ge a,\ b\ge2,\ c\ge b$. Denote the domain including the region or row constraints by $\mathcal D$. For its list of options $Z_1,\ldots,Z_m$ test satisfiability of
\begin{equation}\label{query}
 \mathcal D\ \land\
 \bigwedge_{k=1}^m \operatorname{Bad}(A_0,Z_k;X_k,Y_k).
\end{equation}
Each conjunct includes validity and distinctness of its own points. The independent variables $X_k,Y_k$ allow different collisions for different options. Only the graph and prescribed roots are shared. This is the negation of the required coverage statement after existential closure. In particular, unsatisfiability implies that for each allowed input at least one option works for \emph{every} pair of points.

\subsection{Decision and checks}
All variables are integers. Indices selecting a path expand to conditionals over three choices. Minima and absolute values use comparisons and conditionals. Division and remainder have constant divisor two. Thus \eqref{query} is a quantifier-free linear integer arithmetic query with implicit existential variables. A decision procedure can establish its unsatisfiability over all integers.

\begin{table}[ht]
\centering
\caption{Decision results. Each entry counts unsatisfiable queries out of the number submitted.}\label{results}
\begin{tabular}{lccc}
\toprule
Region & Z3 & cvc5 & Z3, endpoint encoding\\\midrule
$a\ge2$, three landmarks & 1/1 & 1/1 & 1/1\\
$a=1$, three parity regions & 3/3 & 3/3 & 3/3\\
Rows $00,01,02$ & 3/3 & 3/3 & 3/3\\
Rows $11,12,22$ & 3/3 & 3/3 & 3/3\\
\bottomrule
\end{tabular}
\end{table}

The primary run used Z3 5.5.0 \cite{z3}. Each input domain was first checked for satisfiability. The same ten formulas were exported to SMT-LIB and decided by cvc5 1.5.0 \cite{cvc}. An alternative encoding uses objects $(r,h,m)$ with $m=0$ for a vertex and $m=1$ for the edge from $h$ to $h+1$. It takes the minimum of the two endpoint distances directly, so the mixed threshold becomes zero. Table~\ref{results} gives the results. The ten unsatisfiability decisions for \eqref{query}, together with the equivalence above, complete the computer-assisted proofs of Lemmas~\ref{three} and~\ref{two}. This proof relies on solver correctness. We do not claim a proof-assistant formalization.

As a separate check, breadth-first search on each of the 210 cores with $c\le10$ verified the three-landmark choice and all 27,720 unordered placements of two prescribed roots. This check uses ordinary graph distances and normalizes a vector by subtracting its first coordinate. It serves to test indexing and the table independently of the symbolic distance formula.

\section{Completion of the proof}
\begin{theorem}\label{theta}
For a graph with theta core, each of $d=\dim G,\ed G$ satisfies
\[
\begin{array}{ll}
 2\le d\le3 & |A|=0,\\
 L+1\le d\le L+3 & |A|=1,\\
 L\le d\le L+2 & |A|\ge2.
\end{array}
\]
Each upper bound is witnessed by a single set simultaneously resolving vertices and edges.
\end{theorem}
\begin{proof}
The lower bounds follow from Lemma~\ref{local}. In particular, when $A=\{v\}$ the $L$ required landmarks in $T_v-\{v\}$ must be supplemented by a landmark in another tree.

For $|A|\le1$ take the set $Z$ of Lemma~\ref{three}. Then $(A\cup Z,Z)$ is admissible by coordinate extension. If $|A|\ge2$, select any two distinct roots in $A$ and apply Lemma~\ref{two}. Again extend the coordinates to $A\cup Z$. In either case use the augmentation in Section~\ref{red}. Even when a proposed root is already active, adding a leaf on its remaining empty leg removes that leg at unit cost. All residual lengths vanish on $Z$, so admissibility implies $D_V$ and $D_E$. Lemma~\ref{lift} gives both resolutions at cost at most $L+|Z|$.
\end{proof}

\begin{proof}[Proof of Theorem~\ref{main}]
The intervals in Theorem~\ref{theta} have width at most two. The cactus bound and the equality example in Section~1 complete the proof.
\end{proof}

\paragraph{Small pure cores.}
For comparison, we computed both minima directly by enumerating landmark subsets in increasing cardinality on all $\binom{10}{3}-8=112$ pure theta cores with $c\le8$. The subtraction removes $(1,1,c)$, which would give parallel edges. In 101 cases the dimensions coincide, in three $\ed-\dim=1$, and in eight $\ed-\dim=-1$. Both signs thus occur even without pendant trees. The file \texttt{census.csv} records every triple and the two minima, with \texttt{census.py} giving the calculation. These counts play no role in the proof.

\paragraph{Further question.}
The equality example is a cactus. Does every graph with theta core satisfy $|\dim G-\ed G|\le1$? The first row of Theorem~\ref{theta} covers all path attachments. The remaining rows give width two, leaving the question open here.

\paragraph{Reproducibility.}
The ancillary directory contains \texttt{verify.py}, \texttt{second.py}, \texttt{endpoints.py} and \texttt{audit.py} with execution instructions. The ten solver inputs are also provided as plain SMT-LIB files in \texttt{anc/queries/}. The symbolic checks use no external graph data.
\paragraph{AI assistance.}
OpenAI ChatGPT and Google Gemini assisted with mathematical exploration, construction of candidate landmark sets, code and manuscript preparation.

\appendix
\section{Executable decision step}\label{code}
Run with Python 3.12 and \texttt{z3-solver==5.5.0.0}. The slash operator on Z3 integer expressions denotes integer division. In the code, \texttt{long} is the region $a\ge2$. The names \texttt{Br,Cr,Dr,Er} denote reflected vertices. The following listing is the full primary checker.
\small
\begin{verbatim}
from z3 import *
a,b,c,i,j=Ints("a b c i j")
L=[a,b,c]
base=[a>=1,b>=a,b>=2,c>=b]
def mn(x,y):return If(x<y,x,y)
def bad(W,Z,k):
 # points (path, doubled coordinate) 
 x,y,r,s=Ints(" ".join(t+str(k) for t in "xyrs"))
 def pt(t):return If(t==0,2*a,If(t==1,2*b,2*c))
 def domain(t,h):return And(t>=0,t<=2,h>=0,h<=pt(t),Or(t==0,And(h>0,h<pt(t))))
 def d(t,h,p,z):
  l=2*L[p]
  u=mn(2*z,l-2*z+2*a)
  v=mn(l-2*z,2*z+2*a)
  via=mn(h+u,pt(t)-h+v)
  return If(t==p,mn(via,If(h>=2*z,h-2*z,2*z-h)),via)
 D=[d(s,y,*w)-d(r,x,*w) for w in W]
 # x vertex vs y vertex/edge or x edge vs y edge
 def clear(t,h):
  return And([d(t,h,*z)!=0 for z in Z])
 return And(domain(r,x),domain(s,y),Or(r!=s,x!=y),
  Or(And(x%2==0,clear(r,x),If(y%2==0,clear(s,y),D[0]>=1)),And(x%2==1,y%2==1,D[0]==0)),
  *[v==D[0] for v in D[1:]])

def cases():
    O=(0,0)
    B=(1,(a+b-1)/2)
    C=(2,(a+c-1)/2)
    Br=(1,b-B[1])
    Cr=(2,c-C[1])
    D=(1,B[1]+1)
    E=(2,C[1]+1)
    Dr=(1,b-D[1])
    Er=(2,c-E[1])
    I=(0,1)
    yield "long",[a>=2],[],[[O,B,C]]
    for label,conditions,last in [
        ("oddC",[c%2==1],E),
        ("oddB",[c%2==0,b%2==1],D),
        ("even",[c%2==0,b%2==0],O)]:
        yield label,[a==1]+conditions,[],[[B,C,last]]
    table={
        (0,0):[[B,Cr]],
        (0,1):[[D,Cr],[Dr,C]],
        (0,2):[[Br,E],[B,Er]],
        (1,1):[[I,C],[D,C],[O,C]],
        (1,2):[[D,Er],[B,E]],
        (2,2):[[I,B],[B,E],[O,B]]}
    for (p,q),options in table.items():
        region=[i>=int(p!=0),2*i<=L[p],j>=int(q!=0),j<=L[q]-int(q!=0)]
        if p==q: region.append(i<j)
        yield "pair%d%d"%(p,q),region,[(p,i),(q,j)],options

def check(label,region,active,options):
    f=SolverFor("QF_LIA")
    f.add(*base,*region)
    if f.check()!=sat: raise ValueError("empty region "+label)
    # Coordinates on different paths may denote the same pole.
    for k,Z in enumerate(options):
        f.add(bad(active+Z,Z,k))
    ans=f.check()
    print(label,ans,flush=True)
    if ans!=unsat: raise RuntimeError(str(f.model()) if ans==sat else "unknown")
if __name__=="__main__":
    for case in cases(): check(*case)
\end{verbatim}
\end{document}